\documentclass[12pt,a4paper]{amsart}
\usepackage[utf8]{inputenc}
\usepackage[in]{fullpage}
\usepackage{amsfonts,amssymb,amsthm}
\IfFileExists{amsrefs.sty}{\usepackage[alphabetic,nobysame]{amsrefs}}{}
\usepackage{enumitem}
\usepackage{microtype}
\usepackage{tikz}
\usetikzlibrary{arrows.meta,calc}
\usepackage[colorlinks,breaklinks,allcolors=blue]{hyperref}
\numberwithin{equation}{section}
\swapnumbers
\newtheorem{theorem}{Theorem}[section]
\newtheorem*{theorem*}{Theorem}
\newtheorem{lemma}[theorem]{Lemma}
\newtheorem{proposition}[theorem]{Proposition}
\newtheorem{corollary}[theorem]{Corollary}
\theoremstyle{remark}
\newtheorem{remark}[theorem]{Remark}
\setlist[enumerate,1]{label=\textit{\roman*)},ref=\textit{\roman*})}
\newcommand{\CC}{\mathbb C}
\newcommand{\ZZ}{\mathbb Z}
\newcommand{\PP}{\mathbb P}
\DeclareMathOperator{\Pic}{Pic}
\DeclareMathOperator{\rk}{rk}
\DeclareMathOperator{\Hom}{Hom}

\title{Kodaira--Spencer classes and stability of tangent bundle extensions}
\author{F. A. Bogomolov}
\address{Laboratory of Algebraic Geometry and Its Applications, HSE University, Moscow, Russia}
\author{V. S. Zhgoon}
\address{Moscow Institute of Physics and Technology (National Research University), Dolgoprudny, Moscow Region, Russia; HSE University, Moscow, Russia; Scientific Research Institute for System Analysis of the National Research Centre ``Kurchatov Institute'', Moscow, Russia}
\thanks{The research of V. S. Zhgoon was supported by the Russian Science Foundation (project 25-21-00358).}
\date{}

\begin{document}
\begin{abstract}
We study slope stability of extensions of tangent and cotangent bundles on smooth complex projective varieties. For Fano varieties of index one and Picard rank one, we give an independent proof of the stability of the canonical extension. For varieties with ample canonical class and cyclic Picard group, we characterize stability of extensions of the tangent bundle by the trivial line bundle in terms of multiplication of Kodaira--Spencer classes by sections of effective divisors. This yields a sufficient criterion involving the rank of the infinitesimal period map, which we verify for general hypersurfaces of general type. We also establish stability and semistability criteria for extensions by trivial bundles of higher rank under a numerical Picard rank-one hypothesis. As applications, we obtain Chern number inequalities and bounds on the dimension of the space of infinitesimal deformations.
\end{abstract}
\maketitle

\section{Introduction}

The original motivation for this article was to improve a Chern number estimate for Fano varieties and to investigate whether analogous arguments could yield inequalities for varieties of general type. In \cite{Bog78}, the first author obtained the bound $c_1^3(X)\leq72$ for smooth Fano threefolds whose Picard group is generated by the anticanonical class. The argument used the stability of the cotangent bundle, restriction to a surface, and the Bogomolov inequality. Our initial aim was to recover the stronger bound $c_1^3(X)\leq64$, known from the classification of Fano threefolds \cite{Isk78}, by replacing the cotangent bundle with its canonical extension by the trivial line bundle. Increasing the rank without changing the Chern classes improves the coefficient in the Bogomolov inequality. The stability of the canonical extension in the index-one Fano case is well known (see \cite{GKP22,Wu23}). This result was obtained independently by the authors, and we include our proof here. Canonical complex extensions and their stability have also been studied in \cite{GW20,Li21}.

In the course of investigating analogous constructions for varieties of general type, further considerations emerged that shifted the emphasis of the article from Chern number inequalities to the stability of the extensions themselves. The Miyaoka--Yau inequality is already known in much greater generality \cite{Yau78,GKPT19}. Our approach instead uses extensions of the tangent bundle defined by nonzero classes in $H^1(X,T_X)$, the space of infinitesimal deformations. When the Picard group is cyclic and the canonical class is ample, we obtain a necessary and sufficient condition for stability in terms of multiplication of these classes by defining sections of effective divisors. We then derive a sufficient condition expressed in terms of the rank of the infinitesimal period map. Related extension methods for surfaces and their connections with infinitesimal Torelli are developed in \cite{NR14,Reider18}.

The section on hypersurfaces illustrates the relevance of the stability problem and shows that the rank condition on the infinitesimal period map is not vacuous. Using the Jacobian ring and the strong Lefschetz property of monomial Artinian complete intersections, we verify the condition for general smooth hypersurfaces of general type in dimension at least three and for very general surfaces in projective three-space. In particular, the criterion applies even when the canonical class is arbitrarily divisible. The interest of these examples lies in the stability of the extensions rather than in the resulting Chern number inequality, which for hypersurfaces can be checked directly.

Finally, we consider extensions associated with higher-dimensional subspaces of $H^1(X,T_X)$. We establish numerical conditions for their stability and semistability in arbitrary dimension when the N\'eron--Severi group modulo torsion is cyclic. In the case of a numerically primitive canonical class, these conditions apply to the universal extension and yield bounds on the dimension of the space of infinitesimal deformations in terms of Chern numbers. For surfaces, the construction and the numerical bound under the semistability hypothesis go back to Reider \cite{Reider05}; our contribution is to give sufficient conditions for stability in arbitrary dimension.

Throughout, $c_i(X)=c_i(T_X)$, and $K_X$ denotes the canonical class. We write $c_i$ for $c_i(X)$ when no ambiguity is possible. Stability and semistability mean slope stability and slope semistability with respect to the indicated ample divisor.

For the reader's convenience, we recall two results used below.

\begin{theorem*}[Bogomolov--Sommese vanishing {\cite{Laz04}}]
Let $X$ be a smooth complex projective variety and let $L$ be a line bundle admitting a nonzero morphism $L\to\Omega_X^p$, where $1\leq p\leq\dim X$. Then the Iitaka dimension of $L$ satisfies $\kappa(L)\leq p$.
\end{theorem*}

A proof of a refinement of this inequality, together with a description of its equality case, is given in Appendix~\ref{app:bogomolov-sommese}.

\begin{theorem*}[Mehta--Ramanathan restriction theorem {\cite{MR82}}]
Let $(X,H)$ be a smooth complex projective polarized variety of dimension $n\geq2$, and let $E$ be a slope-semistable torsion-free sheaf with respect to $H$. For a general complete intersection $Y$ of $k$ divisors in sufficiently high multiples of $H$, where $1\leq k\leq n-1$, the restriction $E|_Y$ is slope-semistable with respect to $H|_Y$. In particular, if $n\geq3$, one may restrict to a general smooth complete-intersection surface.
\end{theorem*}

\section{Canonical extensions on Fano varieties}

\begin{theorem}
Let $X$ be a smooth complex Fano variety of dimension $n\geq2$ with
$\Pic(X)=\ZZ[H]$, where $H=-K_X$. The canonical extension
\[
0\to\Omega_X^1\to E\to\mathcal O_X\to0
\]
defined by $c_1(K_X)\in H^1(X,\Omega_X^1)$ is slope-stable with respect to $H$.
In particular,
\[
c_1^n\leq\frac{2(n+1)}n c_2c_1^{n-2}.
\]
\end{theorem}

\begin{proof}
The extension class is nonzero since $-K_X$ is ample. Suppose that a
saturated subsheaf $\widetilde F\subset E$ of rank $1\leq k\leq n$
violates stability. Writing $c_1(\widetilde F)=aH$, the slope inequality
gives $a\geq-k/(n+1)>-1$, hence $a\geq0$.
Let $F=\widetilde F\cap\Omega_X^1$ and let $\mathcal I$ be the image of
$\widetilde F$ in $\mathcal O_X$. If $F\neq0$, the exact sequence
$0\to F\to\widetilde F\to\mathcal I\to0$ gives $c_1(F)=bH$ with $b\geq0$
(with the same conclusion if $\mathcal I=0$).
For $j=\rk F>0$, taking determinants gives a nonzero morphism
$\det F=(\bigwedge^j F)^{\vee\vee}\to\Omega_X^j$ extending across
codimension two. If $b=0$, this contradicts the vanishing of global
positive-degree differential forms on a Fano variety. If $b>0$, the
Bogomolov--Sommese theorem \cite{Laz04} excludes this ample line subsheaf
when $j<n$; for $j=n$ the target is $K_X=-H$, which also excludes it.

If $F=0$, then $k=1$. The saturated subsheaf $\widetilde F$ is reflexive,
hence invertible, and its injection into $\mathcal O_X$ identifies it
with $\mathcal O_X(-D)$ for an effective divisor $D$. Since $a\geq0$,
$D=0$, and the injection splits the extension, a contradiction.
Thus $E$ is stable.

By the Mehta--Ramanathan restriction theorem \cite{MR82}, the restriction
of $E$ to a general smooth complete-intersection surface $S$ cut out by
$n-2$ sufficiently high multiples of $H$ is semistable (for $n=2$ take
$S=X$). The Bogomolov inequality on $S$ \cite{Bog78,HL}, together with
$c_i(E)=c_i(\Omega_X^1)$, gives
$(2(n+1)c_2-nc_1^2)\cdot[S]\geq0$. Dividing by the product of the
multiples of $H$ gives the asserted inequality since $H=c_1$.
\end{proof}

\begin{corollary}
Let $X$ be a smooth complex Fano threefold with $\Pic(X)=\ZZ[-K_X]$.
Then $c_1^3\leq64$.
\end{corollary}
\begin{proof}
By Hirzebruch--Riemann--Roch and Kodaira vanishing, $c_1c_2=24\chi(\mathcal O_X)=24$. The assertion follows from the preceding theorem.
\end{proof}

\section{Kodaira--Spencer classes and stability of extensions}

\begin{proposition}\label{prop:criterion}
Let $X$ be a smooth complex projective variety of dimension $n\geq2$,
with $\Pic(X)=\ZZ[H]$, $H$ ample and $K_X=mH$, $m>0$.
For $0\neq\xi\in H^1(X,T_X)$, the corresponding extension
$0\to T_X\to\widetilde E\to\mathcal O_X\to0$ is slope-stable if and only if
$s_D\xi\neq0$ in $H^1(X,T_X(D))$ for every nonzero effective divisor
$D\sim dH$ with $d\leq q=\lfloor m/(n+1)\rfloor$.
\end{proposition}
\begin{proof}
Write $p:\widetilde E\to\mathcal O_X$ for the projection. Suppose that $\widetilde E$ is not slope-stable. Choose a saturated
subsheaf $\widetilde F\subset\widetilde E$ of rank $1\leq k\leq n$
with $\mu_H(\widetilde F)\geq\mu_H(\widetilde E)$. Since $\Pic(X)=\ZZ[H]$,
this gives $c_1(\widetilde F)\geq-kK_X/(n+1)$ numerically.
Set $F=\widetilde F\cap T_X$ and $\mathcal I=p(\widetilde F)$.
The exact sequence
\[
0\to F\to\widetilde F\to\mathcal I\to0
\]
implies $c_1(F)\geq c_1(\widetilde F)$ if $F\neq0$, since
$\mathcal I\subseteq\mathcal O_X$.

If $r=\rk F>0$, taking determinants and tensoring by $K_X$ gives a
nonzero morphism of the line bundle
$L=\det F\otimes\mathcal O_X(K_X)$ into
$\bigwedge^r T_X\otimes\mathcal O_X(K_X)\simeq\Omega_X^{n-r}$.
Here $\det F=(\bigwedge^r F)^{\vee\vee}$, and the determinant morphism
extends across codimension two. We have
\[
c_1(L)\geq\frac{n+1-k}{n+1}K_X>0.
\]
Thus $L$ is ample. If $r=n$, the target is $\mathcal O_X$, an immediate contradiction. The Bogomolov--Sommese vanishing theorem \cite{Laz04} gives
$\kappa(L)\leq n-r<n$, contradicting ampleness.

If $F=0$, then $k=1$. The saturated subsheaf $\widetilde F$ is reflexive,
hence a line bundle, and its injection into $\mathcal O_X$ identifies it
with $\mathcal O_X(-D)$ for an effective divisor $D\sim dH$.
The slope inequality gives $0\leq d\leq q$. If $d=0$, then $D=0$ and
this inclusion splits the original extension, contrary to $\xi\neq0$.
For $d>0$, the inclusion splits the pullback extension, whose class is $s_D\xi$.

Conversely, if $s_D\xi=0$ for an admissible divisor $D$, the pullback splits and gives a rank-one subsheaf of $\widetilde E$ of slope at least $\mu_H(\widetilde E)$. This proves the criterion.

\end{proof}

\begin{theorem}\label{thm:period-stability}
Let $X$ be a smooth complex projective variety of dimension $n\geq 2$ with
$\Pic(X)=\ZZ[H]$, where $H$ is ample and $K_X=mH$ for an integer $m>0$.
Assume that $H^1(X,T_X)\neq 0$. Put
\[
q=\left\lfloor\frac{m}{n+1}\right\rfloor.
\]
Suppose that one of the following holds:
\begin{enumerate}
\item $m\leq n$;
\item $q\geq 1$ and the maximal rank of the elements in the image of the
infinitesimal period map
\[
dP_{n,n}:H^1(X,T_X)\longrightarrow
\Hom(H^0(X,K_X),H^1(X,\Omega_X^{n-1}))
\]
satisfies
\[
\max_{\xi\in H^1(X,T_X)}\rk dP_{n,n}(\xi)>M_X,
\qquad
M_X=\max_{\substack{1\leq d\leq q\\h^0(X,dH)>0}}
\{h^0(X,mH)-h^0(X,(m-d)H)\}.
\]
\item there is no nonzero effective divisor $D\sim dH$ with $1\leq d\leq q$.
\end{enumerate}
In (ii), the indexing set is assumed to be nonempty.
Then the extension corresponding to a general class in $H^1(X,T_X)$ is slope-stable; in cases (i) and (iii) every nonzero class gives a slope-stable extension. Here stability is with respect to $H$.
In particular, the Chern classes of $X$ satisfy the Miyaoka--Yau inequality
\[
K_X^n\leq\frac{2(n+1)}{n}c_2(X)K_X^{n-2}.
\]

\end{theorem}
\begin{proof}
Write $\widetilde E$ for the extension associated with a nonzero class $\xi$. In cases (i) and (iii), Proposition~\ref{prop:criterion} applies directly.
In case (ii), choose a class $\xi$ satisfying the rank condition. For every
admissible effective divisor $D\sim dH$, put $\theta_\xi=dP_{n,n}(\xi)$, given by cup product and contraction \cite{Voisin03}, and let $s_D$ be the defining section of $D$.
The subspace $V_D=s_DH^0(X,K_X-D)\subseteq H^0(X,K_X)$
has dimension $h^0(X,(m-d)H)$. By the rank hypothesis,
\[
\dim\ker\theta_\xi<h^0(X,(m-d)H)=\dim V_D.
\]
Consequently there exists $\eta\in H^0(X,K_X-D)$ such that
$\theta_\xi(s_D\eta)\neq0$. The corresponding pairing factors as
\[
H^1(X,T_X)\xrightarrow{\cdot s_D}H^1(X,T_X(D))
\xrightarrow{\cdot\eta}H^1(X,T_X\otimes\mathcal O_X(K_X))
\simeq H^1(X,\Omega_X^{n-1}).
\]
Its value on $\xi$ is nonzero, so $s_D\xi\neq0$.
Proposition~\ref{prop:criterion} gives stability. The rank condition is
Zariski open in $H^1(X,T_X)$, since $\theta_\xi$ depends linearly on $\xi$.
Since $c_i(\widetilde E)=c_i(T_X)$, the Bogomolov inequality \cite{Bog78,HL} yields
\[
\bigl(2(n+1)c_2(X)-nK_X^2\bigr)H^{n-2}\geq0.
\]
Multiplying by $m^{n-2}$ gives the asserted inequality.

\end{proof}

\begin{remark}
Only effective classes enter the definition of $M_X$; if none exist, the rank condition is unnecessary. If $H^0(X,H)\neq0$ and $q\geq1$, multiplication by powers of a nonzero
section of $H$ shows that
\[
M_X=h^0(X,mH)-h^0(X,(m-q)H).
\]
Thus the rank condition is independent of the choice of the effective
divisor $D$. If $m=n+1$, every nontrivial extension as above is already
slope-semistable: a strictly destabilizing rank-one subsheaf would require
$d<m/(n+1)=1$. Hence the Chern inequality also follows in this case
without a period-map hypothesis.
\end{remark}

\begin{corollary}\label{cor:deformation-invariance}
Let $f:\mathcal X\to B$ be a smooth projective family of complex varieties of dimension $n\geq2$ over a connected complex base. If the hypotheses of Theorem~\ref{thm:period-stability} hold for one fibre $X_{b_0}$, then every fibre $X_b$ satisfies
\[
K_{X_b}^n\leq\frac{2(n+1)}{n}c_2(X_b)K_{X_b}^{n-2}.
\]
\end{corollary}
\begin{proof}
The Chern classes of the relative tangent bundle $T_{\mathcal X/B}$ restrict to the Chern classes of the tangent bundles of the fibres. Their intersection numbers on the fibres are locally constant, and hence constant on the connected base $B$. The inequality for $X_{b_0}$ therefore implies the same inequality for every $X_b$.
\end{proof}
\begin{remark}
In particular, the Picard group and the rank condition on the infinitesimal period map need only be checked on one suitable fibre. The argument transfers the numerical inequality, not the stability of the extension itself.
\end{remark}

\begin{corollary}\label{cor:period-image}
Let $f:\mathcal X\to B$ be a projective family of complex varieties of dimension $n\geq2$, and let $b_0\in B$. Assume that $f$ is smooth over a connected smooth neighbourhood $U$ of $b_0$. After shrinking $U$ if necessary, choose a trivialization of the relevant cohomology local system and consider the local period map $P_{n,n}$ recording the subspace $H^{n,0}$.
Suppose that a general fibre $X_b$ satisfies the assumptions on the Picard group and the canonical class of Theorem~\ref{thm:period-stability}, with the indexing set defining $M_{X_b}$ nonempty. If
\[
\dim P_{n,n}(U)>M_{X_b}\max\{h^{n,0},h^{n-1,1}\}
\]
for a general fibre, then
\[
K_{X_{b_0}}^n\leq\frac{2(n+1)}{n}c_2(X_{b_0})K_{X_{b_0}}^{n-2}.
\]
\end{corollary}
\begin{proof}
At a general point $b\in U$, the rank of the differential of the period map equals the dimension of its image (understood as the generic local image dimension). Its image is a linear subspace of $\Hom(H^0(X_b,K_{X_b}),H^1(X_b,\Omega_{X_b}^{n-1}))$, contained in the image of the infinitesimal period map of $X_b$ by the Kodaira--Spencer map. By Flanders' theorem \cite{Fla62} (see Appendix~\ref{app:flanders}), a linear space of maps of rank at most $M_{X_b}$ has dimension at most $M_{X_b}\max\{h^{n,0},h^{n-1,1}\}$. Thus the image contains an element of rank strictly greater than $M_{X_b}$, and Theorem~\ref{thm:period-stability} applies to $X_b$. The conclusion follows from Corollary~\ref{cor:deformation-invariance} applied over $U$.
\end{proof}

\section{Applications to smooth hypersurfaces}

\begin{corollary}
A general smooth hypersurface $X\subset\PP^{n+1}$ of degree $s\geq n+3$,
$n\geq3$, and a very general smooth surface of degree $s\geq5$ in $\PP^3$
admit slope-stable extensions of the form $0\to T_X\to E\to\mathcal O_X\to0$ for general
classes in $H^1(X,T_X)$.
\end{corollary}
\begin{proof}
By adjunction, $K_X=mH$ with $m=s-n-2>0$, where $H$ is the hyperplane
class. The Picard group condition follows from the Lefschetz hyperplane
theorem for $n\geq3$ and from the Noether--Lefschetz theorem for a very
general surface when $n=2$ \cite{Voisin03}.

First consider the Fermat hypersurface of degree $s$. Its Jacobian ring is
\[
R=\CC[x_0,\ldots,x_{n+1}]/(x_0^{s-1},\ldots,x_{n+1}^{s-1}).
\]
By Griffiths' description of the infinitesimal variation of Hodge
structure \cite{Griffiths69,Voisin03}, $H^0(X,K_X)\simeq R_m$ and
$H^{n-1,1}(X)_{\rm prim}\simeq R_{m+s}$. The degree-$s$ part $R_s$
parametrizes infinitesimal polynomial deformations, and the period
map in such a direction is given by multiplication in $R$.
By the strong Lefschetz theorem for monomial Artinian complete
intersections (Stanley--Watanabe) \cite{Stanley80,Watanabe87}, multiplication by
$\ell^s$, where $\ell=x_0+\cdots+x_{n+1}$, is injective from $R_m$
to $R_{m+s}$ whenever $2m+s\leq (n+2)(s-2)$.
This inequality holds since
\[
(n+2)(s-2)-(2m+s)=(n-1)s>0.
\]
Thus there is a polynomial deformation direction $\xi$ for which
$\theta_\xi$ is injective and has rank $h^0(X,K_X)$.

The graded pieces of the Jacobian rings of smooth hypersurfaces of
fixed degree form vector bundles over the smooth parameter locus:
the partial derivatives form a regular sequence and their Hilbert
function is constant. Multiplication by the fixed polynomial $\ell^s$
defines a morphism between the corresponding graded vector bundles.
Injectivity is an open condition, so the Fermat computation proves
injectivity on a nonempty Zariski open subset of the irreducible
parameter space. In dimension two we intersect this open subset with
the very general Noether--Lefschetz locus; no Picard group assertion
about the Fermat surface is needed.

In particular, $H^1(X,T_X)\neq0$ on this locus. If $q=0$, case (i)
applies. If $q\geq1$, then $m-d>0$ for every $1\leq d\leq q$.
Since $H$ is very ample, $h^0(X,(m-d)H)>0$, and hence
\[
\rk\theta_\xi=h^0(X,K_X)>M_X.
\]
Case (ii) now applies, completing the proof.
\end{proof}

\section{Extensions by trivial bundles of higher rank}

We now consider extensions defined by several independent Kodaira--Spencer
classes. Increasing the rank of the extension without changing its Chern
classes yields stronger numerical inequalities. For surfaces of general type,
this construction and its numerical consequences were studied by Reider
\cite{Reider05}. Here we establish sufficient conditions for slope stability
of these extensions in arbitrary dimension.

\begin{theorem}\label{thm:higher-rank}
Let $X$ be a smooth complex projective variety of dimension $n\geq2$ with
$\operatorname{NS}(X)/\mathrm{tors}=\ZZ[H]$, where $H$ is ample and $K_X\equiv mH$ numerically for an integer $m>0$.
Let $V\subseteq H^1(X,T_X)$ be a subspace of dimension $r>0$. Consider the extension
\[
0\to T_X\to E_V\stackrel{p}{\longrightarrow}V\otimes\mathcal O_X\to0
\]
corresponding to the inclusion $V\hookrightarrow H^1(X,T_X)$ under the natural identification $\operatorname{Ext}^1(V\otimes\mathcal O_X,T_X)\simeq\operatorname{Hom}(V,H^1(X,T_X))$. Write $E=E_V$. If $rm<n+r$, then $E$ is slope-stable
with respect to $H$. If $rm\leq n+r$, then $E$ is slope-semistable.
In either case,
\[
K_X^n\leq\frac{2(n+r)}{n+r-1}c_2(X)K_X^{n-2}.
\]
\end{theorem}

\begin{proof}
Put $N=n+r$. Suppose that a saturated subsheaf $F\subset E$ of rank
$1\leq k<N$ satisfies $\mu_H(F)\geq\mu_H(E)$. Set $G=F\cap T_X$
and $B=p(F)$. Since $B$ is a subsheaf of a trivial bundle, its determinant
has nonpositive degree. Thus, if $a=\rk G>0$, the exact sequence
$0\to G\to F\to B\to0$ gives
\[
c_1(G)H^{n-1}\geq c_1(F)H^{n-1}\geq-\frac{k}{N}K_XH^{n-1}.
\]
Taking determinants yields a nonzero morphism
\[
L=\det G\otimes\mathcal O_X(K_X)\longrightarrow
\bigwedge^a T_X\otimes\mathcal O_X(K_X)\simeq\Omega_X^{n-a}.
\]
The determinant morphism extends across codimension two. Since
$c_1(L)H^{n-1}\geq(1-k/N)K_XH^{n-1}>0$, the numerical rank-one hypothesis
implies that $L$ is ample. If $a=n$, the target is $\mathcal O_X$, an immediate contradiction. Otherwise this contradicts Bogomolov--Sommese vanishing
\cite{Laz04}, which gives $\kappa(L)\leq n-a<n$.

Hence $G=0$, so $F$ injects into $\mathcal O_X^{\oplus r}$ and $k\leq r$.
Write $c_1(F)\equiv-dH$ numerically, with $d\in\ZZ$. Taking determinants of this
injection shows that $d\geq0$. The slope condition gives
\[
0\leq d\leq\frac{km}{N}\leq\frac{rm}{N}.
\]
If $rm<N$, then $d=0$. If $rm\leq N$ and $F$ is strictly destabilizing,
the first upper bound is strict, so again $d=0$.

If $d=0$, a nonzero component of the determinant morphism gives a section of the numerically trivial line bundle $(\det F)^\vee$. Its zero divisor must be empty by ampleness of $H$, so $\det F\simeq\mathcal O_X$. The determinant morphism into
$\bigwedge^k V\otimes\mathcal O_X$ is a nonzero constant decomposable
vector. Its Pl\"ucker coordinates determine a fixed $k$-dimensional
subspace $W\subset V$. The injection of $F$ factors through
$W\otimes\mathcal O_X$ and is an isomorphism outside a subset of
codimension at least two, since its determinant is nowhere zero.
As $F$ is saturated in a locally free sheaf, it is reflexive; hence
this morphism is an isomorphism everywhere. The inclusion $F\subset E$
therefore splits the pullback of the extension to $W\otimes\mathcal O_X$.
But the extension class corresponds to the injective linear map
$V\hookrightarrow H^1(X,T_X)$.
Its restriction to the nonzero subspace $W$ cannot vanish. This proves
the stability and semistability assertions.

Finally, $c_i(E)=c_i(T_X)$ and the Bogomolov inequality \cite{Bog78,HL}
gives $(2Nc_2(X)-(N-1)K_X^2)H^{n-2}\geq0$. Multiplying by $m^{n-2}$
proves the numerical assertion.
\end{proof}

\begin{corollary}\label{cor:universal-extension}
Suppose that $K_X$ is ample and $\operatorname{NS}(X)/\mathrm{tors}=\ZZ[K_X]$, and put
$h=h^1(X,T_X)>0$. The extension corresponding to the identity of
$H^1(X,T_X)$,
\[
0\to T_X\to E\to H^1(X,T_X)\otimes\mathcal O_X\to0,
\]
is slope-stable. In particular,
\[
K_X^n\leq\frac{2(n+h)}{n+h-1}c_2(X)K_X^{n-2}.
\]
\end{corollary}
\begin{proof}
Apply Theorem~\ref{thm:higher-rank} with $m=1$ and $r=h$.
\end{proof}

\begin{corollary}
Under the hypotheses of Corollary~\ref{cor:universal-extension}, put
$A=K_X^n$ and $B=c_2(X)K_X^{n-2}$. If $A>2B$, then
\[
h^1(X,T_X)\leq\frac{2nB-(n-1)A}{A-2B}.
\]
\end{corollary}
\begin{proof}
Rearrange $(n+h-1)A\leq2(n+h)B$.
\end{proof}

\begin{corollary}
For a surface satisfying the hypotheses of Theorem~\ref{thm:higher-rank},
if $m\leq2$ and $h^1(X,T_X)\geq2$, then
$K_X^2\leq\frac83c_2(X)$. If moreover $m=1$ and $K_X^2>2c_2(X)$, then
\[
h^1(X,T_X)\leq\frac{3c_2(X)-K_X^2}{K_X^2-2c_2(X)}.
\]
\end{corollary}
\begin{proof}
The first assertion follows by taking $n=r=2$. The second is the preceding corollary in dimension two.
The resulting bound agrees with Reider's bound under the semistability
hypothesis \cite[Proposition 1.1]{Reider05}.
\end{proof}

\begin{remark}
Under the additional assumption $\Pic(X)=\ZZ[H]$, choose a basis $\xi_1,\xi_2$ of $V$ for $r=2$. The remaining possible destabilizing subsheaves when the
numerical hypothesis fails have zero intersection with $T_X$.
A rank-one such subsheaf is $\mathcal O_X(-dH)$ with $d\leq m/(n+2)$;
its projection is given by two sections $s_1,s_2$ of $dH$, not both zero,
and the lifting condition is $s_1\xi_1+s_2\xi_2=0$ in
$H^1(X,T_X(dH))$. For a rank-two subsheaf the determinant of its projection
defines an effective divisor $D\sim dH$ with $d\leq2m/(n+2)$.
The adjugate of the projection, defined away from codimension two and
extended by reflexivity, gives a morphism $\mathcal O_X(-D)^{\oplus2}\to F$.
Its composition with the projection is multiplication by $s_D$.
Consequently $s_D\xi_1=s_D\xi_2=0$ in $H^1(X,T_X(D))$.
These conditions suggest further criteria involving the infinitesimal
period map.
\end{remark}

\begin{remark}
The same deformation-invariance argument as in Corollary~\ref{cor:deformation-invariance} applies to the strengthened Chern number inequality of Theorem~\ref{thm:higher-rank}. If its hypotheses hold for one fibre of a smooth projective family over a connected base, with a fixed subspace of dimension $r$ on that fibre, then
\[
K_{X_b}^n\leq\frac{2(n+r)}{n+r-1}c_2(X_b)K_{X_b}^{n-2}
\]
for every fibre $X_b$. In particular, one may take $r=h^1(X_{b_0},T_{X_{b_0}})$ when Corollary~\ref{cor:universal-extension} applies to $X_{b_0}$. This does not give the same bound with $r=h^1(X_b,T_{X_b})$ on an arbitrary fibre, since the dimension of the space of infinitesimal deformations may jump.
\end{remark}

\appendix
\section{A geometric proof of Flanders' theorem}
\label{app:flanders}

For completeness, we give a proof of the classical bound of Flanders \cite{Fla62} using the Borel fixed-point theorem. This approach is related to the study of Fano schemes of determinantal varieties in \cite{CI15}.

\begin{lemma}
Let $G$ be a connected reductive algebraic group, $M$ a finite-dimensional rational $G$-module, and $Z\subset M$ a closed $G$-invariant cone. If $Z$ contains a linear subspace $W$ of dimension $d$, then the closure of the orbit of $W$ under a fixed Borel subgroup $B\subset G$ in $\operatorname{Gr}(d,M)$ contains a $B$-invariant subspace of dimension $d$ contained in $Z$.
\end{lemma}
\begin{proof}
The locus of subspaces contained in $Z$ is closed in the Grassmannian: each homogeneous equation of $Z$ must vanish identically on the tautological subspace. This locus is $G$-invariant and projective. The closure of the $B$-orbit of $W$ is therefore a nonempty complete $B$-variety, to which the Borel fixed-point theorem applies.
\end{proof}

\begin{theorem}[Flanders]\label{thm:flanders}
Let $U,V$ be complex vector spaces of dimensions $b,a$, respectively, and let $W\subset\Hom(V,U)$ be a linear subspace whose elements have rank at most $r$. Then
\[
\dim W\leq r\max\{a,b\}.
\]
\end{theorem}
\begin{proof}
The assertion is immediate if $r\geq\min\{a,b\}$. Otherwise consider the action of $G=\operatorname{GL}(U)\times\operatorname{GL}(V)$ on $M=U\otimes V^*$, given by $(g,h)A=gAh^{-1}$. The determinantal cone of maps of rank at most $r$ is closed and $G$-invariant. By the preceding lemma we may replace $W$ by a Borel-invariant subspace $W_0$ of the same dimension contained in this cone.

Choose bases $(e_i)$ of $U$ and $(f_j)$ of $V$ and take upper triangular matrices in the first factor and lower triangular matrices in the second. The weights of the diagonal torus on $M$ are pairwise distinct, with one-dimensional weight spaces spanned by $e_i\otimes f_j^*$. Hence $W_0$ is spanned by a subset of these matrix units. Invariance under the root subgroups implies that if $(i,j)$ belongs to this subset, so does every $(i',j')$ with $i'\leq i$ and $j'\leq j$. Thus the subset is a Young diagram with row lengths $a\geq\lambda_1\geq\cdots\geq\lambda_b\geq0$.

There exists $0\leq k\leq r$ such that $\lambda_{k+1}\leq r-k$. Indeed, otherwise the diagram would contain the cells $(1,r+1),(2,r),\ldots,(r+1,1)$, and the sum of the corresponding matrix units would have rank $r+1$. The diagram is consequently contained in the union of the first $k$ rows and the first $r-k$ columns. Therefore
\begin{align*}
\dim W=\dim W_0&\leq ka+(b-k)(r-k)\\
&\leq r\max\{a,b\}.
\end{align*}
\end{proof}

\begin{remark}
The representation-theoretic interpretation of the argument is given by the exterior Cauchy decomposition
\[
\bigwedge^d(U\otimes V^*)\simeq
\bigoplus_{\lambda\vdash d}\mathbb S_\lambda U\otimes\mathbb S_{\lambda^{\mathsf t}}V^*,
\]
where the partitions fit in the $b\times a$ rectangle and $\mathbb S_\lambda$ denotes the Schur functor. This decomposition is multiplicity-free. For the chosen Borel subgroup, the highest-weight line of each summand is represented by the decomposable vector $\bigwedge_{(i,j)\in\lambda}(e_i\otimes f_j^*)$. Under the Pl\"ucker embedding these lines correspond precisely to the Borel-invariant subspaces described above. Thus the fixed-point argument can also be viewed as a reduction to highest-weight lines.
\end{remark}

\section{A refinement of the Bogomolov--Sommese inequality}
\label{app:bogomolov-sommese}

Let $X$ be a smooth complex projective variety of dimension $n$ and
$L\subset\Omega_X^i$ an invertible subsheaf, with $1\leq i\leq n$.
We give a proof of the Bogomolov--Sommese inequality which also describes
the relation between $L$ and the general fibres of the rational maps
defined by its plurisections.

For a line bundle $L$ on $X$, denote by
\[
\mathbb V(L)=\operatorname{Spec}_X
\left(\operatorname{Sym}^{\bullet}L^\vee\right)
\]
the total space of the corresponding line bundle and by
$\pi:\mathbb V(L)\to X$ its natural projection.
For every positive integer $m$ there is a canonical morphism over $X$,
\[
\mu_m:\mathbb V(L)\longrightarrow\mathbb V(L^{\otimes m}),
\qquad v\longmapsto v^{\otimes m},
\]
defined by the inclusion of the subalgebra
\[
\bigoplus_{k\geq0}\operatorname{Sym}^{km}L^\vee
\subset\operatorname{Sym}^{\bullet}L^\vee.
\]
Given $s\in H^0(X,L^{\otimes m})$, regard $s$ as a morphism
$X\to\mathbb V(L^{\otimes m})$ and define the cyclic cover $Y$ by base change:
\begin{center}
\begin{tikzpicture}[x=1cm,y=1cm,>=Stealth]
\node (Y) at (0,1.5) {$Y$};
\node (VL) at (5.4,1.5) {$\mathbb V(L)$};
\node (X) at (0,0) {$X$};
\node (VLm) at (5.4,0) {$\mathbb V(L^{\otimes m})$};
\draw[->] (Y) -- node[above]{$j$} (VL);
\draw[->] (Y) -- node[left]{$p$} (X);
\draw[->] (VL) -- node[right]{$\mu_m$} (VLm);
\draw[->] (X) -- node[below]{$s$} (VLm);
\end{tikzpicture}
\end{center}
\[
Y=X\times_{\mathbb V(L^{\otimes m})}\mathbb V(L).
\]
Since $\mu_m$ is finite and flat of degree $m$, so is
$p:Y\longrightarrow X$.

Let $\tau\in H^0(\mathbb V(L),\pi^*L)$ denote the tautological section.
The cyclic cover $Y$ can be described inside $\mathbb V(L)$ by the equation
\[
\tau^{\otimes m}=\pi^*s.
\]
Indeed, on the fibre product
$P=\mathbb V(L)\times_X\mathbb V(L^{\otimes m})$, whose natural projection
to $X$ is again denoted by $\pi$, there are tautological sections
\[
\tau_1\in H^0(P,\pi^*L),\qquad
\tau_2\in H^0(P,\pi^*(L^{\otimes m})).
\]
The graph of $\mu_m$ and the inverse image of the section $s$ are defined,
respectively, by the equations
\[
\tau_1^{\otimes m}=\tau_2,\qquad
\tau_2=\pi^*s.
\]
Eliminating $\tau_2$ yields the asserted equation for $Y$.
In particular, the section $\tau_Y=j^*\tau\in H^0(Y,p^*L)$ satisfies
\[
\tau_Y^{\otimes m}=p^*s.
\]

\begin{lemma}\label{lem:ratios-plurisections}
Let $s_1,s_2\in H^0(X,L^{\otimes m})$ be nonzero sections, where $m>0$.
Put $f=s_1/s_2$. Then for every local section $\omega$ of the subsheaf
$L\subset\Omega_X^i$ the following identity of rational differential
forms holds:
\[
df\wedge\omega=0.
\]
\end{lemma}

\begin{proof}
Denote the natural inclusion by $r:L\hookrightarrow\Omega_X^i$.
For any nonzero section $s\in H^0(X,L^{\otimes m})$, consider the cyclic
cover $p:Y\longrightarrow X$ constructed above.

Choose an irreducible component of $Y$ dominating $X$, endowed with its
reduced structure, and a projective resolution of its singularities.
Denote by $\rho:\widetilde Y\to Y$ the composition of the resolution
with the inclusion of the component, and put
\[
q=p\circ\rho:\widetilde Y\longrightarrow X.
\]
On $\widetilde Y$ we have a section
\[
\tau=\rho^*\tau_Y\in H^0(\widetilde Y,q^*L),\qquad
\tau^{\otimes m}=\rho^*(p^*s)=q^*s.
\]
Write $q^\star:q^*\Omega_X^j\to\Omega_{\widetilde Y}^j$
for the natural pullback homomorphism on differential forms of degree $j$;
we use the same notation for the induced pullback of sections.
Consider the composition
\[
q^*L\xrightarrow{q^*r}q^*\Omega_X^i
\xrightarrow{q^\star}\Omega_{\widetilde Y}^i.
\]
The image of $\tau$ under this composition is a global holomorphic
differential form
\[
\beta\in H^0(\widetilde Y,\Omega_{\widetilde Y}^i).
\]
Since $\widetilde Y$ is a smooth projective variety, the form $\beta$
is closed.

Pass to an open subset $U\subset X$ on which $L$ is trivialized by
a generator $e$. Put
\[
\eta=r(e),\qquad s=he^{\otimes m}.
\]
On $q^{-1}(U)$ we have $\tau=gq^*e$, where $g^m=q^*h$.
Consequently, $\beta=gq^\star\eta$.
The identity $d\beta=0$ gives
\[
dg\wedge q^\star\eta+gq^\star d\eta=0.
\]
Multiplying by $mg^{m-1}$, we obtain
\[
q^\star(dh\wedge\eta+mh\,d\eta)=0.
\]
Since $q$ is dominant and generically \'etale, the pullback of differential
forms is injective. Hence
\begin{equation}\label{eq:cyclic-cover-identity}
dh\wedge\eta+mh\,d\eta=0.
\end{equation}
Now write $s_1=f_1e^{\otimes m}$, $s_2=f_2e^{\otimes m}$.
Multiplying \eqref{eq:cyclic-cover-identity} for $h=f_1$ by $f_2$ and
the corresponding identity for $h=f_2$ by $f_1$, and subtracting, we obtain
\[
(f_2df_1-f_1df_2)\wedge\eta=0.
\]
Thus
\[
df\wedge\eta=d\left(\frac{f_1}{f_2}\right)\wedge\eta=0.
\]
Since every local section $\omega$ of $L$ on $U$ is proportional to
$\eta$, this proves the lemma.
\end{proof}

\begin{lemma}\label{lem:wedge-annihilator}
Let $V$ be a finite-dimensional vector space and
$0\ne\eta\in\bigwedge^i V$. Consider the space
\[
A_\eta=\{\theta\in V:\theta\wedge\eta=0\}.
\]
Then
\[
\dim A_\eta\leq i.
\]
Moreover, if $\theta_1,\ldots,\theta_l$ are linearly independent elements of
$A_\eta$, then
\[
\eta=\theta_1\wedge\dots\wedge\theta_l\wedge\gamma
\]
for some $\gamma\in\bigwedge^{i-l}V$.
\end{lemma}
\begin{proof}
Extend $\theta_1,\ldots,\theta_l$ to a basis of $V$ and expand $\eta$ in
the corresponding basis of exterior monomials. The identity
$\theta_j\wedge\eta=0$ implies that every monomial with nonzero coefficient
contains $\theta_j$ as an exterior factor. This proves both assertions.
\end{proof}

\begin{theorem}\label{thm:refined-bogomolov-sommese}
Let $X$ be a smooth complex projective variety of dimension $n$ and
$L\subset\Omega_X^i$ an invertible subsheaf, where $1\leq i\leq n$.
Denote by
\[
\mathcal A_L=
\ker\left(\Omega_X^1\xrightarrow{\wedge L}
\Omega_X^{i+1}\otimes L^\vee\right)
\]
the exterior annihilator of $L$. Thus $\mathcal A_L$ consists of local
one-forms $\theta$ such that $\theta\wedge\omega=0$ for every local
section $\omega$ of $L$; it suffices to check this for a local generator
of $L$. Then the following assertions hold:
\begin{enumerate}
\item We have
\[
\kappa(X,L)\leq\rk\mathcal A_L\leq i.
\]
\item If $F$ is a general fibre of the rational map $\varphi_m$ defined by
a nonempty complete linear system $|L^{\otimes m}|$, then at a general
point $x\in F$,
\[
\operatorname{Ann}(T_xF)\subseteq\mathcal A_L|_x.
\]
\item If $\kappa(X,L)=i$, a local generator of $L$ is a decomposable form
at a general point of $X$, and the distribution defined by its contraction
kernels is algebraically integrable. Its general leaves coincide with the
connected components of the general fibres of the Iitaka map.
\end{enumerate}
\end{theorem}

\begin{proof}
If $\kappa(X,L)=-\infty$, the first inequality in (i) is immediate,
and the second follows from Lemma~\ref{lem:wedge-annihilator} applied to
$V=T_x^*X$ at a general point $x$. Otherwise, for a nonempty complete
linear system $|L^{\otimes m}|$, consider the rational map
\[
\varphi_m:X\dashrightarrow
\PP(H^0(X,L^{\otimes m})^\vee)
\]
and denote by $Z_m$ the closure of its image.

For any nonzero section $s\in H^0(X,L^{\otimes m})$, consider the resolution
of singularities of a dominating component of the corresponding cyclic
cover:
\begin{center}
\begin{tikzpicture}[x=1cm,y=1cm,>=Stealth]
\node (Yt) at (0,3.8) {$\widetilde Y$};
\node (Y) at (2.9,2.7) {$Y$};
\node (VL) at (7.5,2.7) {$\mathbb V(L)$};
\node (X) at (2.9,1.1) {$X$};
\node (VLm) at (7.5,1.1) {$\mathbb V(L^{\otimes m})$};
\node (Z) at (0,0) {$Z_m$};
\draw[->] (Yt)--node[above right]{$\rho$}(Y);
\draw[->] (Y)--node[above]{$j$}(VL);
\draw[->] (Y)--node[right]{$p$}(X);
\draw[->] (VL)--node[right]{$\mu_m$}(VLm);
\draw[->] (X)--node[below]{$s$}(VLm);
\draw[->] (Yt) to[bend right=15] node[above,sloped]{$q$}(X);
\draw[->,dashed] (X)--node[below right]{$\varphi_m$}(Z);
\draw[->,dashed] (Yt)--node[left]{$\psi_m$}(Z);
\end{tikzpicture}
\end{center}
Here $q=p\circ\rho$ and $\psi_m=\varphi_m\circ q$.
By Lemma~\ref{lem:ratios-plurisections}, the differentials of ratios
of nonzero global sections of $L^{\otimes m}$ belong to $\mathcal A_L$
wherever the ratios are regular. They span the image of the cotangent map
of $\varphi_m$ at a general point $x\in X$. Thus
\[
\operatorname{Im}(d\varphi_m)_x^*\subseteq\mathcal A_L|_x.
\]
Applying Lemma~\ref{lem:wedge-annihilator} to $V=T_x^*X$, we obtain
\[
\dim Z_m\leq\rk\mathcal A_L\leq i.
\]
Taking the Iitaka dimension yields (i).

Let $F$ be a general fibre of $\varphi_m$ and put $l=\dim Z_m$.
At a general point $x\in F$ we have
\[
\operatorname{Ann}(T_xF)=\operatorname{Im}(d\varphi_m)_x^*.
\]
Consequently, the inclusion just obtained can be written as
\[
\operatorname{Ann}(T_xF)\subseteq A_{\eta_x},
\]
where $\eta_x$ is the value of a local generator of $L$ at $x$.
This proves (ii). In particular, if $\theta_1,\ldots,\theta_l$ is a basis
of the conormal space to $F$ at $x$, then by
Lemma~\ref{lem:wedge-annihilator},
\[
\eta_x=\theta_1\wedge\dots\wedge\theta_l\wedge\gamma_x.
\]
\begin{center}
\begin{tikzpicture}[x=1cm,y=1cm,>=Stealth]
\definecolor{fiber}{RGB}{15,118,110}
\definecolor{transverse}{RGB}{180,107,19}
\foreach \x in {0,1.55,3.1,4.65,6.2}{
  \path[fill=fiber!8,draw=fiber,line width=.65pt] (\x-0.44,2.0) -- (\x+0.44,2.46) -- (\x+0.44,5.25) -- (\x-0.44,4.79) -- cycle;
  \draw[dashed,gray] (\x,2.12)--(\x,.7);
}
\path[fill=gray!8,draw=gray!80,line width=.65pt] (3.1,.65) ellipse (4cm and .52cm);
\foreach \x in {0,1.55,3.1,4.65,6.2}{\fill[gray!85] (\x,.65) circle (1.6pt);}
\fill (3.1,3.5) circle (2pt) node[below left] {$x$};
\draw[->,fiber,line width=1.1pt] (3.1,3.5)--node[right,near end,text=fiber]{$T_xF$}(3.1,4.9);
\draw[->,transverse,line width=1.1pt] (3.1,3.5)--(5.3,3.5);
\node at (-.65,5.3) {$X$};
\node at (6.85,1.6) {$\varphi_m$};
\node[below] at (3.1,.08) {$Z_m,\quad\dim Z_m=l$};
\end{tikzpicture}
\end{center}
\[
\eta_x=
\underbrace{\theta_1\wedge\cdots\wedge\theta_l}_{\text{conormal forms}}
\wedge\gamma_x.
\]
The form $\eta_x$ contains a basis of the conormal space to a general
fibre as exterior factors. Thus, if $\dim F<n-i$, we would have
\[
l=n-\dim F>i.
\]
But in that case a differential form of degree $i$ would contain more
than $i$ linearly independent exterior factors, forcing $\eta_x=0$.
This contradicts the nonzero inclusion $L\subset\Omega_X^i$ at a general
point.

In particular, if $\kappa(X,L)=i$, then for sufficiently divisible $m$,
\[
\eta_x=c_x\theta_1\wedge\dots\wedge\theta_i
\]
with $c_x\ne0$. Thus $\eta_x$ is decomposable and
\[
A_{\eta_x}=\operatorname{Ann}(T_xF).
\]
Its contraction kernel coincides with the tangent space to the general
fibre:
\[
\{v\in T_xX:\iota_v\eta_x=0\}=T_xF.
\]
For sufficiently divisible $m$ the map $\varphi_m$ is birationally
equivalent to the Iitaka map. Hence the distribution defined by $L$
is algebraically integrable in the equality case, and its general leaves
coincide with the connected components of the general fibres of the
Iitaka map. This proves (iii).
\end{proof}

\end{document}